\documentclass[aop,amsmath,preprint]{imsart}
\RequirePackage{amsthm,amsmath,amsfonts,amssymb}
\RequirePackage[numbers,sort&compress]{natbib}
\RequirePackage[hidelinks]{hyperref}

\startlocaldefs
\numberwithin{equation}{section}

\theoremstyle{plain}
\newtheorem{theorem}{Theorem}[section]
\newtheorem{corollary}[theorem]{Corollary}
\newtheorem{lemma}[theorem]{Lemma}

\DeclareMathOperator{\Cov}{Cov}
\newcommand{\E}{\mathbb E}
\newcommand{\Prob}{\mathbb P}
\newcommand{\ind}{\mathbf 1}
\newcommand{\iu}{\mathrm i}

\endlocaldefs

\begin{document}

\begin{frontmatter}
\pdfsubject{Probability theory, MSC 60F17, 60F05, 60G10}
\title{Newman's invariance principle for demimartingales}
\runtitle{Newman's invariance principle for demimartingales}
\runauthor{Newman's invariance principle for demimartingales}

\begin{aug}
\author[A]{\fnms{Zihang}~\snm{Fang}\thanksref{equal}\ead[label=e1]{jiuxun@mail.ustc.edu.cn}\orcid{0009-0001-6001-8638}}
\author[A]{\fnms{Jinfeng}~\snm{Li}\thanksref{equal}\ead[label=e2]{beez@mail.ustc.edu.cn}\orcid{0009-0008-6718-4728}}
\address[A]{School of Mathematical Sciences, University of Science and Technology of China\\
  \printead{e1,e2}}
\thankstext[*]{equal}{Both authors contributed equally to this work and share first authorship.}
\end{aug}

\begin{abstract}
We prove the invariance principle conjectured by Newman in 1984. Let $S_j$
be the partial sums of strictly stationary ergodic increments $(X_k)$ in
$L^2$. We assume $\E[X_{j+1}f(S_1,\ldots,S_j)]\ge0$ for each $j\ge1$ and
each bounded Borel coordinatewise nondecreasing $f$. If the covariance sum
$\sigma^2=\operatorname{Var}(X_1)+2\sum_{h\ge1}\Cov(X_1,X_{1+h})$ is finite
and positive, the linear interpolation of $S_j/\sqrt n$ at times $j/n$
converges in law to Brownian motion with variance parameter $\sigma^2$,
in the uniform topology on each compact time interval. We compare
characteristic functions over overlapping blocks and use a maximal
inequality to prove tightness.
\end{abstract}



\end{frontmatter}
\thispagestyle{plain}

\section{Introduction and main results}

Newman and Wright introduced demimartingales to study maximal inequalities
for dependent sums~\cite[Proposition~2]{NewmanWright82}. For integrable
real increments $(X_k)_{k\ge1}$, let $S_0=0$ and $S_j=\sum_{k=1}^j X_k$.
In the bounded-test form of the demimartingale condition, for every
$j\ge1$ and every bounded Borel coordinatewise nondecreasing
$f\colon\mathbb R^j\to\mathbb R$ we require
\begin{equation}\label{eq:demi}
 \E[X_{j+1}f(S_1,\ldots,S_j)]\ge0.
\end{equation}
For a martingale $(S_j)$, $\E[X_{j+1}\mid S_1,\ldots,S_j]=0$ gives
\eqref{eq:demi}. For centered associated increments, the expectation in
\eqref{eq:demi} is a covariance of coordinatewise nondecreasing functions
of the increments and is therefore nonnegative.

Newman conjectured a Brownian limit under~\eqref{eq:demi} for square-integrable
stationary ergodic increments with finite positive long-run variance
\cite[Conjecture~23]{Newman84}. We prove the following form of his conjecture.

\begin{theorem}[Newman's conjecture]\label{thm:main}
Let $(X_k)_{k\ge1}$ be a strictly stationary ergodic real sequence with
$X_1\in L^2$ whose partial sums satisfy~\eqref{eq:demi}. Write
$\gamma_h=\Cov(X_1,X_{1+h})$ for $h\ge0$ and suppose that
$0<\sigma^2=\gamma_0+2\sum_{h\ge1}\gamma_h<\infty$.
The linearly interpolated process
\begin{equation}\label{eq:process}
 U_n(t)=\frac{S_{\lfloor nt\rfloor}+(nt-\lfloor nt\rfloor)X_{\lfloor nt\rfloor+1}}
             {\sqrt n},\qquad t\ge0,
\end{equation}
restricted to $[0,T]$ converges in law in the uniform norm to $\sigma W$
for every $T>0$, where $W$ is standard Brownian motion.
\end{theorem}

With Newman's normalization~\cite[(5.8)]{Newman84}, the conclusion is
$U_n/\sigma\Rightarrow W$ in $C[0,T]$.

Hadjikyriakou~\cite[Definition~3 and Theorem~6]{Hadjikyriakou17} proved
a scalar central limit theorem for strong demimartingales with identically
distributed increments. The strong demimartingale condition requires
$\Cov(g(X_{j+1}),f(S_1,\ldots,S_j))\ge0$ for every nondecreasing $g$ and
every coordinatewise nondecreasing $f$ whenever the covariance is defined.
The theorem also assumes a finite third absolute moment and
\[
 \frac1n\sum_{1\le i<j\le n}\Cov(X_i,X_j)\longrightarrow0.
\]
For stationary increments with nonnegative covariances, the left-hand side
is at least $(1-h/n)\gamma_h$ for $1\le h<n$. Letting $n\to\infty$
gives $\gamma_h=0$ for every $h\ge1$.

For the scalar limit below, our argument uses only functions of one
past partial sum at a time.

\begin{corollary}[Scalar central limit theorem]\label{cor:scalar}
Let $(X_k)$ satisfy the strict stationarity, ergodicity, square integrability
and long-run variance hypotheses of Theorem~\ref{thm:main}. Suppose that
\begin{equation}\label{eq:single}
 \E[X_{j+1}f(S_k)]\ge0\qquad(1\le k\le j)
\end{equation}
for every $j\ge1$ and every bounded nondecreasing $f\colon\mathbb R\to\mathbb R$.
Then $S_n/\sqrt n\Rightarrow\mathcal N(0,\sigma^2)$.
\end{corollary}

\paragraph*{Organization}
In Section~\ref{sec:comparison} we compare the effect of a block increment
on the characteristic function with that of an independent Gaussian
increment of the same variance. Covariances across the block boundary
control the linear term. For the quadratic term, we apply the ergodic
theorem to the centered squares of the block increments, averaging over
all starting positions. In Section~\ref{sec:limits} we derive the scalar
limit and iterate the comparison to obtain the joint limits. The scalar
limit and convergence of the second moments give the uniform integrability
of $S_m^2/m$ needed for tightness.

\paragraph*{Conventions and notation}
We write $\Rightarrow$ for convergence in distribution. An empty sum is zero.

\section{Characteristic function comparison}\label{sec:comparison}

We compare the characteristic functions at the endpoints of an
interval and obtain a Gaussian factor for the increment between them.
The linear term in this comparison is controlled by the covariance of
a block increment with an earlier partial sum.

\subsection{Monotone tests and covariance bounds}

Both~\eqref{eq:demi} and~\eqref{eq:single} allow the constant tests
$f\equiv1$ and $f\equiv-1$, so $\E X_k=0$ for every $k$ by stationarity.

For $h\ge1$ and $M>0$, the test $f_M=(-M)\vee(X_1\wedge M)$ is a bounded
nondecreasing function of $S_1=X_1$. At $j=h$ either condition gives
$\E[X_{h+1}f_M]\ge0$. By dominated convergence,
\[
 |f_M-X_1|^2=(|X_1|-M)_+^2\le X_1^2\in L^1,
 \qquad
 \E|f_M-X_1|^2\xrightarrow[M\to\infty]{}0.
\]
By Cauchy--Schwarz and stationarity,
\[
 \big|\E[X_{h+1}f_M]-\E[X_{h+1}X_1]\big|
 =\big|\E[X_{h+1}(f_M-X_1)]\big|
 \le \sqrt{\E X_1^2\,\E|f_M-X_1|^2}\longrightarrow0.
\]
Thus $\gamma_h=\E[X_{h+1}X_1]=\lim_{M\to\infty}\E[X_{h+1}f_M]\ge0$,
and $\sum_{h\ge1}\gamma_h=(\sigma^2-\gamma_0)/2<\infty$.

Fix an integer $b\ge1$. For $j\ge0$, set
\[
 B_j=S_{j+b}-S_j,\qquad v_b=\E S_b^2=\E B_j^2,\qquad
 \kappa_b=\sum_{h\ge1}\min(h,b)\gamma_h.
\]
For $0\le k\le j$, stationarity gives
\[
 \Cov(B_j,S_k)
 =\Cov\!\left(\sum_{\ell=j+1}^{j+b}X_\ell,\sum_{i=1}^k X_i\right)
 =\sum_{i=1}^k\sum_{\ell=j+1}^{j+b}\gamma_{\ell-i}.
\]
At lag $h=\ell-i$, we have $j+1\le\ell\le\min(j+b,j+h)$ and $i=\ell-h$.
Thus at most $\min(h,b)$ pairs contribute. Since $\gamma_h\ge0$,
\[
 0\le\Cov(B_j,S_k)\le\Cov(B_j,S_j)\le\kappa_b
 \qquad(0\le k\le j).
\]

Grouping the terms in $v_b$ by lag gives
\[
 \begin{aligned}
 v_b&=\sum_{i,\ell=1}^b\gamma_{|\ell-i|}
     =b\gamma_0+2\sum_{h=1}^{b-1}(b-h)\gamma_h,\\
 b\sigma^2-v_b&=2\sum_{h=1}^{b-1}h\gamma_h+2b\sum_{h\ge b}\gamma_h
     =2\kappa_b.
 \end{aligned}
\]
For each $h$, $\min(h/b,1)\to0$ and $0\le\min(h/b,1)\gamma_h\le\gamma_h$.
Dominated convergence therefore gives
\begin{equation}\label{eq:limits}
 \frac{\kappa_b}{b}=\sum_{h\ge1}\min(h/b,1)\gamma_h\longrightarrow0,
 \qquad
 \frac{v_b}{b}=\sigma^2-\frac{2\kappa_b}{b}\longrightarrow\sigma^2.
\end{equation}
Under~\eqref{eq:demi}, we use Newman's monotone majorant
argument~\cite[Proposition~25]{Newman84} to bound the expectation of a
block increment times a complex exponential. For indices
$0\le k_1,\ldots,k_d\le j$ and real coefficients $\alpha_1,\ldots,\alpha_d$,
we have
\begin{equation}\label{eq:phase}
 \left|\E\!\left[B_j e^{\iu\sum_{r=1}^d\alpha_r S_{k_r}}\right]\right|
 \le \sum_r|\alpha_r|\Cov(B_j,S_{k_r})
 \le \kappa_b\sum_r|\alpha_r|.
\end{equation}
For $j=0$ the phase is constant and $\E B_0=0$. For $j\ge1$ and
$\varphi\in\mathbb R$, set
\[
 g(s)=\sum_r|\alpha_r|s_r-\cos\!\left(\sum_r\alpha_r s_r-\varphi\right),
 \qquad g_M(s)=(-M)\vee(g(s)\wedge M),\quad M>0.
\]
The function $g$ is coordinatewise nondecreasing, since
\[
 \frac{\partial g}{\partial s_r}
 =|\alpha_r|+\alpha_r\sin\!\left(\sum_\ell\alpha_\ell s_\ell-\varphi\right)\ge0.
\]
Clipping preserves monotonicity. Write $\mathbf S=(S_{k_1},\ldots,S_{k_d})$.
For $1\le m\le b$, $g_M(\mathbf S)$ is a bounded coordinatewise nondecreasing
function of $S_1,\ldots,S_{j+m-1}$, even if indices repeat or vanish.
Summing~\eqref{eq:demi} over $m$ gives
\[
 0\le\sum_{m=1}^b\E[X_{j+m}g_M(\mathbf S)]=\E[B_jg_M(\mathbf S)].
\]
By Cauchy--Schwarz,
\[
 |B_jg_M(\mathbf S)|\le |B_j|\left(1+\sum_r|\alpha_r||S_{k_r}|\right)\in L^1.
\]
Dominated convergence and $\E B_j=0$ now give
\[
 0\le\lim_{M\to\infty}\E[B_jg_M(\mathbf S)]
 =\E[B_jg(\mathbf S)]
 =\sum_r|\alpha_r|\Cov(B_j,S_{k_r})
 -\operatorname{Re}\!\left(e^{-\iu\varphi}\E[B_j e^{\iu\sum_r\alpha_r S_{k_r}}]\right).
\]
Now~\eqref{eq:phase} follows from $\sup_\varphi\operatorname{Re}(e^{-\iu\varphi}z)=|z|$
and $\Cov(B_j,S_{k_r})\le\kappa_b$.

\subsection{The block comparison lemma}

When comparing the endpoints $a,c$, we can include partial sums at
indices $k_r\le a$ with fixed coefficients in the phase. This lets us
iterate the comparison over successive intervals.

\begin{lemma}\label{lem:interval}
Under the hypotheses of Theorem~\ref{thm:main}, let $0\le a\le c$ be
integers depending on $n$, with $(c-a)/n\to\Delta<\infty$. Fix an integer
$p\ge0$ and real coefficients $\theta,\beta_1,\ldots,\beta_p$. For integer indices
$0\le k_r\le a$, possibly depending on $n$, define
\[
 F_j=\exp\!\left(\frac{\iu}{\sqrt n}
      \left[\theta S_j+\sum_{r=1}^p\beta_r S_{k_r}\right]\right),
 \qquad j\ge a.
\]
Then $\E F_c-e^{-\theta^2\sigma^2\Delta/2}\E F_a\to0$.
For $p=0$ the hypotheses of Corollary~\ref{cor:scalar} suffice.
\end{lemma}

\begin{proof}
We compare increments of length $b$ at all starting positions, first
letting $n\to\infty$ with $b$ fixed and then letting $b\to\infty$.

\paragraph*{Step 1. The telescoping sum}
Set
\[
 u=\frac{\theta}{\sqrt n},\qquad q=e^{-u^2v_b/(2b)},\qquad
 G_j=q^{c-j}F_j\quad(j\ge a).
\]
Then $q^b$ is the characteristic function of $\mathcal N(0,v_b)$ at $u$.
Since $F_{j+b}=F_j e^{\iu uB_j}$,
\[
 q^b(G_{j+b}-G_j)
 =q^{c-j}(F_{j+b}-q^bF_j)
 =G_j(e^{\iu uB_j}-q^b).
\]
Telescoping in $j$ gives
\[
 \sum_{j=a}^{c-1}(G_{j+b}-G_j)
 =\sum_{r=0}^{b-1}\sum_{j=a}^{c-1}(G_{j+r+1}-G_{j+r})
 =\sum_{r=0}^{b-1}(G_{c+r}-G_{a+r}).
\]
Hence
\begin{equation}\label{eq:telescope}
 q^b\sum_{r=0}^{b-1}(G_{c+r}-G_{a+r})
 =\sum_{j=a}^{c-1}G_j(e^{\iu u B_j}-q^b).
\end{equation}
For $a\le k\le c$ and $0\le r<b$, we use $0<q\le1$ and $|F_{k+r}|=1$ to obtain
\[
 \bigl|q^b\E G_{k+r}-q^{c-k}\E F_k\bigr|
 =q^{c-k}\bigl|\E[(q^{b-r}-1)F_{k+r}+(F_{k+r}-F_k)]\bigr|
 \le 1-q^{b-r}+\E|F_{k+r}-F_k|.
\]
Here $1-q^{b-r}\le b(1-q)$. By $|e^{\iu x}-1|\le|x|$ and stationarity,
\[
 \E|F_{k+r}-F_k|
 =\E|e^{\iu u(S_{k+r}-S_k)}-1|
 \le |u|\sum_{\ell=1}^r\E|X_{k+\ell}|
 =|u|r\,\E|X_1|.
\]
For fixed $b$, $q\to1$ and $u\to0$. Averaging over $r$ gives, uniformly for $a\le k\le c$,
\[
 \begin{aligned}
 \left|\frac{q^b}{b}\sum_{r=0}^{b-1}\E G_{k+r}-q^{c-k}\E F_k\right|
 &\le\frac1b\sum_{r=0}^{b-1}
       \bigl|q^b\E G_{k+r}-q^{c-k}\E F_k\bigr|\\
 &\le b(1-q)+\frac{b-1}{2}|u|\,\E|X_1|=o(1).
 \end{aligned}
\]
Taking $k=c$ and $k=a$, respectively, we obtain
\[
 \frac{q^b}{b}\sum_{r=0}^{b-1}\E G_{c+r}=\E F_c+o(1),
 \qquad
 \frac{q^b}{b}\sum_{r=0}^{b-1}\E G_{a+r}=q^{c-a}\E F_a+o(1).
\]
Subtracting gives
\begin{equation*}\tag{\ref*{eq:telescope}a}\label{eq:endpoints}
 \frac{q^b}{b}\sum_{r=0}^{b-1}\E[G_{c+r}-G_{a+r}]
 =\E F_c-q^{c-a}\E F_a+o(1).
\end{equation*}

\paragraph*{Step 2. Expansion and the linear term}
For real $x$, Taylor's formula gives
\[
 e^{\iu x}-1-\iu x+\frac{x^2}{2}
 =x^2\int_0^1(1-t)(1-e^{\iu tx})\,dt.
\]
For $0\le t\le1$, $|1-e^{\iu tx}|\le\min\{2,|x|\}$. Since $B_j$ has the
law of $S_b$ and $\E S_b^2<\infty$, dominated convergence gives
\[
 n\sup_{j\ge0}\E\left|e^{\iu u B_j}-1-\iu uB_j+\frac{u^2 B_j^2}{2}\right|
 \le \theta^2\,\E\!\left[S_b^2\min\{1,|uS_b|/2\}\right]\longrightarrow0.
\]
For $y=u^2v_b/2$ we also have
\[
 0\le q^b-1+y=\int_0^y(y-t)e^{-t}\,dt
 \le\frac{y^2}{2}=\frac{u^4v_b^2}{8}=O(n^{-2}).
\]
Subtracting the expansions and setting $H_j=B_j^2-v_b$, we get
\[
 e^{\iu u B_j}-q^b=\iu u B_j-\frac{u^2}{2}H_j+R_{n,j},
 \qquad \sup_j\E|R_{n,j}|=o(n^{-1}).
\]
By~\eqref{eq:telescope} and~\eqref{eq:endpoints},
\[
 \E F_c-q^{c-a}\E F_a
 =\frac1b\sum_{j=a}^{c-1}\E\!\left[G_j(e^{\iu uB_j}-q^b)\right]+o(1).
\]
Substitution gives
\begin{equation*}\tag{\ref*{eq:telescope}b}\label{eq:decomposition}
 \E F_c-q^{c-a}\E F_a
 =\frac{\iu u}{b}\sum_{j=a}^{c-1}\E[G_jB_j]
 -\frac{u^2}{2b}\sum_{j=a}^{c-1}\E[G_jH_j]
 +\frac{1}{b}\sum_{j=a}^{c-1}\E[G_jR_{n,j}]+o(1).
\end{equation*}
Since $|G_j|\le1$ for $a\le j<c$ and $(c-a)/n\to\Delta$,
\[
 \left|\frac1b\sum_{j=a}^{c-1}\E[G_jR_{n,j}]\right|
 \le\frac{c-a}{b}\sup_j\E|R_{n,j}|=\frac{c-a}{bn}\,o(1)=o(1).
\]

For $a\le j<c$, applying~\eqref{eq:phase} to the phase of $F_j$ gives
\[
 |\E[G_jB_j]|=q^{c-j}|\E[F_jB_j]|
 \le\kappa_b\left(|u|+\sum_r\frac{|\beta_r|}{\sqrt n}\right)
 =\frac{\kappa_b}{\sqrt n}\left(|\theta|+\sum_r|\beta_r|\right).
\]
When $p=0$, the proof of~\eqref{eq:phase} uses only a test of $S_j$,
so~\eqref{eq:single} suffices. Summing over $j$ yields
\begin{equation*}\tag{\ref*{eq:telescope}c}\label{eq:linear}
 \left|\frac{\iu u}{b}\sum_{j=a}^{c-1}\E[G_j B_j]\right|
 \le\frac{|u|}{b}\sum_{j=a}^{c-1}|\E[G_jB_j]|
 \le\frac{c-a}{n}|\theta|\left(|\theta|+\sum_r|\beta_r|\right)
      \frac{\kappa_b}{b}.
\end{equation*}

\paragraph*{Step 3. Averaging the quadratic term}
For fixed $b$ our goal is to show that
\begin{equation}\label{eq:ergodic}
 \frac1n\sum_{j=a}^{c-1}\E[G_jH_j]\longrightarrow0.
\end{equation}
We first replace $H_j$ in~\eqref{eq:ergodic} by $H_{j+r}$ for a fixed integer
$r\ge0$. With $s=\min(r,c-a)$, a change of index gives
\[
 \begin{aligned}
 \sum_{j=a}^{c-1}G_j(H_j-H_{j+r})
 &=\sum_{j=a}^{c-r-1}(G_{j+r}-G_j)H_{j+r}\\
 &\quad+\sum_{j=a}^{a+s-1}G_jH_j-\sum_{j=c-s}^{c-1}G_jH_{j+r}.
 \end{aligned}
\]
The two boundary sums contain $2s\le2r$ terms in all. For $a\le j<c-r$,
\[
 \begin{aligned}
 |G_{j+r}-G_j|
 &=q^{c-j-r}\bigl|e^{\iu u(S_{j+r}-S_j)}-q^r\bigr|\\
 &\le\min\{2,|u||S_{j+r}-S_j|\}+r(1-q).
 \end{aligned}
\]
By stationarity, $(S_{j+r}-S_j,H_{j+r})$ has the law of $(S_r,H_r)$.
Since $|G_j|\le1$ for $a\le j<c$,
\[
 \begin{aligned}
 \left|\frac1n\sum_{j=a}^{c-1}\E[G_j(H_j-H_{j+r})]\right|
 &\le \frac{2r}{n}\E|H_0|+
 \frac1n\sum_{j=a}^{c-r-1}\E\!\left[|G_{j+r}-G_j|\,|H_{j+r}|\right]\\
 &\le\frac{2r}{n}\E|H_0|+\frac{c-a}{n}
 \left(\E[|H_r|\min\{2,|uS_r|\}]+r(1-q)\E|H_0|\right).
 \end{aligned}
\]
The bound tends to zero since $q\to1$ and dominated convergence applies
with majorant $2|H_r|\in L^1$.

For fixed $L\ge1$, set $\overline H_{j,L}=L^{-1}\sum_{r=0}^{L-1}H_{j+r}$.
Averaging over these $L$ shifts and using stationarity gives
\[
 \begin{aligned}
 \left|\frac1n\sum_{j=a}^{c-1}\E[G_jH_j]\right|
 &=\left|\frac1n\sum_{j=a}^{c-1}\E[G_j\overline H_{j,L}]\right|+o(1)\\
 &\le\frac1n\sum_{j=a}^{c-1}\E|\overline H_{j,L}|+o(1)
 =\frac{c-a}{n}\,\E|\overline H_{0,L}|+o(1).
 \end{aligned}
\]
Since $H_j=(X_{j+1}+\cdots+X_{j+b})^2-v_b$, the sequence $(H_j)$ is stationary
and ergodic. The ergodic theorem gives $\overline H_{0,L}\to\E H_0=0$
almost surely. As $0\le(-\overline H_{0,L})_+\le v_b$, bounded convergence gives
\[
 \E|\overline H_{0,L}|
 =\E\overline H_{0,L}+2\E[(-\overline H_{0,L})_+]
 =2\E[(-\overline H_{0,L})_+]\xrightarrow[L\to\infty]{}0.
\]
Taking the upper limit in $n$ for fixed $L$, we obtain
\[
 \limsup_{n\to\infty}\left|\frac1n\sum_{j=a}^{c-1}\E[G_jH_j]\right|
 \le\Delta\,\E|\overline H_{0,L}|\xrightarrow[L\to\infty]{}0.
\]

By~\eqref{eq:ergodic}, the quadratic term in~\eqref{eq:decomposition} satisfies
\[
 -\frac{u^2}{2b}\sum_{j=a}^{c-1}\E[G_jH_j]
 =-\frac{\theta^2}{2b}\,\frac1n\sum_{j=a}^{c-1}\E[G_jH_j]=o(1).
\]
Also,
\[
 q^{c-a}
 =\exp\!\left(-\frac{\theta^2}{2}\frac{v_b}{b}\frac{c-a}{n}\right)
 \longrightarrow e^{-\theta^2(v_b/b)\Delta/2}.
\]
Combining~\eqref{eq:decomposition} and~\eqref{eq:linear} with $|\E F_a|\le1$ and~\eqref{eq:limits}, we obtain
\[
 \begin{aligned}
 &\limsup_{n\to\infty}
 \left|\E F_c-e^{-\theta^2\sigma^2\Delta/2}\E F_a\right|\\
 &\qquad\le \Delta|\theta|\left(|\theta|+\sum_{r=1}^p|\beta_r|\right)\frac{\kappa_b}{b}
 +\left|e^{-\theta^2(v_b/b)\Delta/2}-e^{-\theta^2\sigma^2\Delta/2}\right|
 \xrightarrow[b\to\infty]{}0.
 \end{aligned}\qedhere
\]
\end{proof}

\section{Proof of the invariance principle}\label{sec:limits}

Each application of Lemma~\ref{lem:interval} contributes one Gaussian
factor to the joint characteristic function. For tightness we use the
scalar limit together with convergence of the second moments.

\subsection{Central limit theorem and finite-dimensional convergence}

Under the hypotheses of Corollary~\ref{cor:scalar}, take
$p=0$, $a=0$ and $c=n$ in Lemma~\ref{lem:interval}. Since $F_0=1$ and $\Delta=1$,
\[
 \E e^{\iu\theta S_n/\sqrt n}=\E F_n
 =e^{-\theta^2\sigma^2/2}\E F_0+o(1)
 \longrightarrow e^{-\theta^2\sigma^2/2}.
\]
L\'evy's continuity theorem proves Corollary~\ref{cor:scalar}.

Now assume the hypotheses of Theorem~\ref{thm:main}. Fix
$0=t_0<t_1<\cdots<t_d\le T$ and $\theta_1,\ldots,\theta_d\in\mathbb R$.
Write $k_\ell=\lfloor nt_\ell\rfloor$ and set
\[
 \Phi_{n,\ell}=\E\exp\!\left(\frac{\iu}{\sqrt n}
     \sum_{r=1}^{\ell}\theta_r(S_{k_r}-S_{k_{r-1}})\right),
 \qquad \Phi_{n,0}=1.
\]

For $d=2$, we keep the first increment in the phase while varying the second. Set
\[
 F_j=\exp\!\left(\frac{\iu}{\sqrt n}
        \bigl[\theta_2 S_j+(\theta_1-\theta_2)S_{k_1}\bigr]\right),
 \qquad j\ge k_1.
\]
At the two endpoints,
\[
 \E F_{k_1}=\E e^{\iu\theta_1 S_{k_1}/\sqrt n}=\Phi_{n,1},\qquad
 \E F_{k_2}=\E e^{\iu[\theta_1 S_{k_1}+\theta_2(S_{k_2}-S_{k_1})]/\sqrt n}
 =\Phi_{n,2}.
\]
Applying Lemma~\ref{lem:interval} on $[k_1,k_2]$ and then on $[0,k_1]$, we get
\[
 \begin{aligned}
 \Phi_{n,2}
 &=e^{-\sigma^2\theta_2^2(t_2-t_1)/2}\Phi_{n,1}+o(1)\\
 &=e^{-\sigma^2\theta_2^2(t_2-t_1)/2}\,e^{-\sigma^2\theta_1^2t_1/2}+o(1).
 \end{aligned}
\]

For general $d$, fix $1\le\ell\le d$. For $j\ge k_{\ell-1}$ set
\[
 \begin{aligned}
 F_j&=\exp\!\left(\frac{\iu}{\sqrt n}
 \left[\theta_\ell S_j+\sum_{r=1}^{\ell-1}(\theta_r-\theta_{r+1})S_{k_r}\right]\right)\\
 &=\exp\!\left(\frac{\iu}{\sqrt n}
 \left[\sum_{r=1}^{\ell-1}\theta_r(S_{k_r}-S_{k_{r-1}})
    +\theta_\ell(S_j-S_{k_{\ell-1}})\right]\right).
 \end{aligned}
\]
Thus $\E F_{k_{\ell-1}}=\Phi_{n,\ell-1}$ and $\E F_{k_\ell}=\Phi_{n,\ell}$.
Since $(k_\ell-k_{\ell-1})/n\to t_\ell-t_{\ell-1}$, Lemma~\ref{lem:interval} gives
\[
 \Phi_{n,\ell}
 =e^{-\sigma^2\theta_\ell^2(t_\ell-t_{\ell-1})/2}\Phi_{n,\ell-1}+o(1).
\]
Iterating for fixed $d$ yields
\[
 \Phi_{n,d}
 =\prod_{\ell=1}^d e^{-\sigma^2\theta_\ell^2(t_\ell-t_{\ell-1})/2}+o(1)
 \longrightarrow
 \exp\!\left(-\frac{\sigma^2}{2}
             \sum_{\ell=1}^d\theta_\ell^2(t_\ell-t_{\ell-1})\right).
\]
This is the characteristic function of the increments of $\sigma W$.
By L\'evy's continuity theorem and the continuous map taking cumulative sums,
\[
 \left(\frac{S_{k_\ell}}{\sqrt n}\right)_{\ell=1}^d
 \Rightarrow\bigl(\sigma W(t_\ell)\bigr)_{\ell=1}^d.
\]
Interpolation preserves this limit, since for every $\eta>0$ stationarity gives
\[
 \Prob\!\left(\max_{1\le\ell\le d}
 \left|U_n(t_\ell)-\frac{S_{k_\ell}}{\sqrt n}\right|>\eta\right)
 \le\sum_{\ell=1}^d\Prob(|X_{k_\ell+1}|>\eta\sqrt n)
 =d\,\Prob(|X_1|>\eta\sqrt n)\longrightarrow0.
\]

\paragraph*{The role of ergodicity}
Let $(\varepsilon_j)$ be independent symmetric signs and let $A$ be uniform
on $\{1,2\}$, independent of the signs. Then $X_j=A\varepsilon_j$ is
a stationary martingale difference sequence with
\[
 \E[X_{j+1}\mid A,\varepsilon_1,\ldots,\varepsilon_j]=0,\qquad
 \gamma_h=0\ (h\ge1),\qquad \sigma^2=\E A^2=5/2.
\]
Since $|X_j|=A$ is shift invariant and nonconstant, the sequence is not
ergodic. Conditional on $A=a$, the classical central limit theorem gives
$S_n/\sqrt n\Rightarrow\mathcal N(0,a^2)$. Averaging over $A$ gives the non-Gaussian limit
\[
 \frac{S_n}{\sqrt n}\Rightarrow
 \tfrac12\mathcal N(0,1)+\tfrac12\mathcal N(0,4).
\]

\subsection{Tightness}

Fix $T>0$. We use~\eqref{eq:max} to bound the oscillation of $U_n$
on short intervals by the tails of $S_m^2/m$.

\paragraph*{A maximal inequality}
For $\lambda>0$, let $A_k=\{\max_{1\le j\le k}S_j\ge\lambda\}$,
$A_0=\varnothing$ and $I_k=\ind_{A_k}$. Summation by parts gives
\[
 S_m I_m
 =\sum_{k=1}^m(S_k I_k-S_{k-1}I_{k-1})
 =\sum_{k=1}^m S_k(I_k-I_{k-1})+\sum_{k=1}^{m-1} X_{k+1}I_k.
\]
On the first crossing event $A_k\setminus A_{k-1}$ we have $S_k\ge\lambda$.
Since $I_k$ is nondecreasing in $S_1,\ldots,S_k$,~\eqref{eq:demi}
gives $\E[X_{k+1}I_k]\ge0$. Hence
\[
 \E[S_m I_m]\ge\sum_{k=1}^m\E[S_k\ind_{A_k\setminus A_{k-1}}]
 \ge\lambda\sum_{k=1}^m\Prob(A_k\setminus A_{k-1})
 =\lambda\Prob(A_m).
\]
Splitting at $S_m=\lambda/2$, we obtain
\[
 \begin{aligned}
 \lambda\Prob(A_m)
 &\le \E[S_m\ind_{A_m\cap\{S_m<\lambda/2\}}]
    +\E[S_m\ind_{A_m\cap\{S_m\ge\lambda/2\}}]\\
 &\le \frac{\lambda}{2}\Prob(A_m)+\E[S_m\ind_{\{S_m\ge\lambda/2\}}]\\
 &\le \frac{\lambda}{2}\Prob(A_m)+\frac2\lambda\E[S_m^2\ind_{\{S_m\ge\lambda/2\}}].
 \end{aligned}
\]
Thus $\Prob(A_m)\le 4\lambda^{-2}\E[S_m^2\ind_{\{S_m\ge\lambda/2\}}]$.

The same bound holds for $-S$. Indeed, if $g$ is an admissible test
in~\eqref{eq:demi}, so is $s\mapsto-g(-s)$, and hence
\[
 \E[(-X_{j+1})g(-S_1,\ldots,-S_j)]
 =\E[X_{j+1}(-g(-S_1,\ldots,-S_j))]\ge0.
\]
Adding the two bounds and using the disjointness of the terminal tails gives
(cf.~\cite[proof of Corollary~6, (25)]{NewmanWright82})
\begin{equation}\label{eq:max}
 \Prob\!\left(\max_{1\le k\le m}|S_k|\ge\lambda\right)
 \le\frac{4}{\lambda^2}
       \E[S_m^2\ind_{\{|S_m|\ge\lambda/2\}}].
\end{equation}

\paragraph*{The modulus of continuity}
Let $Y_m=S_m^2/m$ and $Y=\sigma^2 Z^2$ with $Z\sim\mathcal N(0,1)$.
By Corollary~\ref{cor:scalar} and~\eqref{eq:limits},
\[
 Y_m\Rightarrow Y,\qquad \E Y_m=\frac{v_m}{m}\longrightarrow\sigma^2=\E Y.
\]
For fixed $K>0$, the function $y\mapsto y\wedge K$ is bounded and
continuous on $[0,\infty)$. Thus
\[
 \begin{aligned}
 \E[Y_m\ind_{\{Y_m\ge2K\}}]
 &\le 2\E[(Y_m-K)_+]=2\bigl(\E Y_m-\E[Y_m\wedge K]\bigr),\\
 \limsup_{m\to\infty}\E[Y_m\ind_{\{Y_m\ge2K\}}]
 &\le 2\bigl(\E Y-\E[Y\wedge K]\bigr)
 =2\E[(Y-K)_+]\xrightarrow[K\to\infty]{}0.
 \end{aligned}
\]
Increasing $K$ to cover finitely many initial terms proves uniform integrability.

Given $\varepsilon>0$ and $0<\delta<1$, set
\[
 m=\lceil n\delta\rceil,\qquad \lambda=\frac{\varepsilon\sqrt n}{4},
 \qquad N=\left\lceil\frac{nT}{m}\right\rceil,\qquad
 x_\ell=\frac{\ell m}{n}\quad(0\le\ell\le N).
\]
On each block $[x_\ell,x_{\ell+1}]$, linear interpolation gives
\[
 \sup_{x_\ell\le t\le x_{\ell+1}}|U_n(t)-U_n(x_\ell)|
 =\frac1{\sqrt n}\max_{0\le k\le m}|S_{\ell m+k}-S_{\ell m}|.
\]
Suppose all $N$ maxima are at most $\lambda$. Since $m/n\ge\delta$,
any $s\le t$ in $[0,T]$ with $t-s\le\delta$ lie in one block or two
adjacent blocks. In one block the oscillation is at most $2\lambda/\sqrt n$.
For adjacent blocks with left endpoints $x$ and $y$,
\[
 |U_n(t)-U_n(s)|
 \le |U_n(s)-U_n(x)|+|U_n(y)-U_n(x)|+|U_n(t)-U_n(y)|
 \le \frac{3\lambda}{\sqrt n}.
\]
Thus $\omega(U_n,\delta)=\sup_{s,t\in[0,T],\,|t-s|\le\delta}|U_n(t)-U_n(s)|$
is at most $3\varepsilon/4$. By the union bound, stationarity and~\eqref{eq:max},
\[
 \begin{aligned}
 \Prob(\omega(U_n,\delta)>\varepsilon)
 &\le\sum_{\ell=0}^{N-1}\Prob\!\left(\max_{0\le k\le m}|S_{\ell m+k}-S_{\ell m}|\ge\lambda\right)\\
 &=N\,\Prob\!\left(\max_{1\le k\le m}|S_k|\ge\lambda\right)\\
 &\le\left(\frac{nT}{m}+1\right)\frac{4m}{\lambda^2}
       \E[Y_m\ind_{\{Y_m\ge\lambda^2/(4m)\}}].
 \end{aligned}
\]
For $n\ge1/\delta$, we have $m\le n\delta+1\le2n\delta$, so
\[
 \left(\frac{nT}{m}+1\right)\frac{4m}{\lambda^2}
 =\frac{64}{\varepsilon^2}\left(T+\frac mn\right)
 \le \frac{64(T+2)}{\varepsilon^2},
 \qquad
 \frac{\lambda^2}{4m}=\frac{\varepsilon^2n}{64m}\ge\frac{\varepsilon^2}{128\delta}.
\]
Uniform integrability now gives
\[
 \limsup_{n\to\infty}\Prob(\omega(U_n,\delta)>\varepsilon)
 \le\frac{64(T+2)}{\varepsilon^2}\sup_{m\ge1}
 \E[Y_m\ind_{\{Y_m\ge\varepsilon^2/(128\delta)\}}]
 \xrightarrow[\delta\downarrow0]{}0.
\]
Since $U_n(0)=0$, the sequence is tight in $C[0,T]$. The finite-dimensional
limits identify every subsequential limit as the law of $\sigma W$ on
$[0,T]$. This proves Theorem~\ref{thm:main}.

\section*{Statement on AI use}
AI tools helped check the entire manuscript and suggested ideas for the proof.

\end{document}